\documentclass[11pt]{article}
\usepackage[T1]{fontenc}
\usepackage[margin=1in]{geometry}
\usepackage{amsmath,amssymb,amsthm}
\usepackage{tikz}
\usetikzlibrary{arrows.meta,decorations.markings}
\usepackage[hidelinks]{hyperref}

\newtheorem{theorem}{Theorem}
\newtheorem*{conjecture}{Conjecture}
\newtheorem*{citedtheorem}{Theorem}
\newtheorem{lemma}{Lemma}[section]
\newtheorem{proposition}[lemma]{Proposition}
\newtheorem{corollary}[lemma]{Corollary}
\theoremstyle{definition}
\newtheorem{definition}[lemma]{Definition}
\theoremstyle{remark}
\newtheorem{remark}[lemma]{Remark}

\newcommand{\Unknot}{\bigcirc}
\newcommand{\degrees}{\operatorname{deg}_z}
\newcommand{\poly}{\mathcal I}
\newcommand{\Z}{\mathbb Z}
\newcommand{\R}{\mathbb R}
\tikzset{
  strand/.style={line width=.7pt},
  directed/.style={
    strand,postaction={decorate},
    decoration={markings,mark=at position .14 with {\arrow{Stealth[length=4.5pt]}}}
  },
  directedmid/.style={
    strand,postaction={decorate},
    decoration={markings,mark=at position .62 with {\arrow{Stealth[length=4.5pt]}}}
  },
  crossing/.style={strand,preaction={draw=white,line width=3.1pt}},
  posedge/.style={line width=.7pt},
  negedge/.style={line width=.7pt,densely dashed},
  nd/.style={rectangle,fill=black,inner sep=2pt},
  bv/.style={circle,fill=black,inner sep=1.6pt},
  wv/.style={circle,draw,fill=white,line width=.6pt,inner sep=1.5pt}
}

\title{The canonical genus of Whitehead doubles\\ of prime alternating knots}
\author{Avishy Carmi}
\date{}

\begin{document}
\maketitle

\begin{abstract}
In 2002 Tripp conjectured that the canonical genus of a Whitehead double
of a knot equals the crossing number of the knot. The conjecture fails
for some composite knots, and in its current form, shaped by Nakamura,
Brittenham--Jensen and Jang--Lee, it concerns prime alternating knots.
We prove it: if \(K\) is a prime alternating knot, then every Whitehead
double of \(K\), with any number of twists and either clasp, has
canonical genus equal to the crossing number \(c(K)\). The proof
computes one coefficient of the HOMFLY--PT polynomial. For a connected
alternating diagram \(D\) with \(c\geq2\) crossings, Morton's inequality
bounds the \(z\)-degree of the polynomial of the reverse parallel of
\(D\) by \(2c-1\), and we show that the coefficient of \(z^{2c-1}\) is
\((v-v^{-1})\beta(\Gamma)\), where \(\beta(\Gamma)\) is Crapo's beta
invariant of a checkerboard graph \(\Gamma\) of \(D\). The formula
follows from Kato's signed interior polynomial by a
deletion--contraction argument, and \(\beta(\Gamma)>0\) when \(D\) is a
reduced diagram of a prime knot.
\end{abstract}

\section{Introduction}\label{sec:intro}

Seifert's algorithm turns any diagram of a knot into an orientable
surface bounded by the knot. The \emph{canonical genus} \(g_c(K)\) of a
knot \(K\) is the least genus of a surface obtained in this way from a
diagram of \(K\). It is at least the Seifert genus \(g(K)\), the least
genus of any orientable surface spanning \(K\), and Whitehead doubles
are the standard examples in which the two differ. Every Whitehead
double has Seifert genus at most one. In 2002, however, Tripp
\cite{Tripp} showed that the Whitehead doubles of the torus knot of
type \((2,n)\) have canonical genus \(n\), which is the crossing number
of that knot, and he conjectured that the canonical genus of a
Whitehead double of any knot is the crossing number of the knot. The
statement has been narrowed twice since then. In the form in which it
stands today, it reads as follows.

\begin{conjecture}[Tripp's conjecture for prime alternating knots]
Let \(K\) be a prime alternating knot with crossing number \(c(K)\).
Then every Whitehead double of \(K\) has canonical genus \(c(K)\).
\end{conjecture}

This paper proves the conjecture. Write \(W_\epsilon(K,f)\) for the
Whitehead double of \(K\) with \(f\) full twists and clasp sign
\(\epsilon=\pm1\), write \(P_L(v,z)\) for the HOMFLY--PT polynomial of a
link \(L\), and \(\degrees P_L\) for its degree in \(z\). The conventions
are fixed in Section~\ref{sec:conventions}.

\begin{theorem}[Tripp's conjecture for prime alternating knots]\label{thm:genus}
Let \(K\) be a prime alternating knot. For every \(f\in\Z\) and either
clasp sign \(\epsilon\),
\[
  \degrees P_{W_\epsilon(K,f)}=2c(K)
  \qquad\text{and}\qquad
  g_c\bigl(W_\epsilon(K,f)\bigr)=c(K).
\]
\end{theorem}

In words: the canonical genus of any Whitehead double of a prime
alternating knot equals the crossing number of the knot. By contrast,
each of these doubles has Seifert genus one
(Remark~\ref{rem:genus-one}), so the two genera differ by \(c(K)-1\).

\paragraph{History of the conjecture.}
Tripp stated the conjecture for all knots. Nakamura \cite{Nakamura}
proved it for \(2\)-bridge knots. He also found that for the torus knot
of type \((4,3)\), which is not alternating, the polynomial bound
described below falls short of the crossing number, and he restated the
conjecture for alternating knots. Gruber \cite{Gruber} proved it for
algebraic alternating knots, and Brittenham and Jensen
\cite{BrittenhamJensen} for alternating pretzel knots. Brittenham and
Jensen also observed that the degree equality in
Theorem~\ref{thm:genus}, on which all these proofs rely, can fail for
composite alternating knots, and they formulated the conjecture for
prime alternating knots. Jang and Lee \cite{JangLee12} and Miura
\cite{Miura} added further families of alternating knots. Finally,
Jang and Lee \cite{JangLee} showed that for composite knots the
conjecture itself is false: if \(K\) is the connected sum of the torus
knots of types \((2,m)\) and \((2,n)\), with \(m,n\geq3\) odd, then the
Whitehead doubles of \(K\) have canonical genus \(c(K)-1\). In the same
paper they proved the conjecture for every other alternating knot of
braid index three and restated it for prime knots.
Theorem~\ref{thm:genus} settles the conjecture for all prime
alternating knots. For prime knots that are not alternating the
question remains open, and Nakamura's example shows that the polynomial
bound alone does not decide it.

\paragraph{The method.}
All known cases of the conjecture, like ours, rest on Morton's
inequality \cite{Morton}: for every oriented link diagram \(B\) with
\(c(B)\) crossings and \(s(B)\) Seifert circles,
\begin{equation}\label{eq:morton}
  \degrees P_B\leq c(B)-s(B)+1 .
\end{equation}
For a knot diagram the right-hand side is twice the genus of the
surface that Seifert's algorithm builds from \(B\), so
\(\degrees P_K\leq 2g_c(K)\) for every knot \(K\). On the other hand, a
diagram of \(K\) with \(c(K)\) crossings yields diagrams of all
Whitehead doubles of \(K\) whose Seifert surfaces have genus \(c(K)\)
(Lemma~\ref{lem:upper}). The conjecture therefore follows from the
equality \(\degrees P_{W_\epsilon(K,f)}=2c(K)\), and a skein relation at
the clasp reduces this equality to a statement about the two boundary
curves of an annulus around \(K\).

Here is that statement. For a link diagram \(D\), let \(L(D)\) be its
\emph{blackboard reverse double}: the boundary of a thin ribbon that
follows \(D\) in the plane of the diagram, with the two edges of the
ribbon oriented in opposite directions (Section~\ref{sec:doubles}). It
is also known as the reverse parallel of \(D\) with the blackboard
framing. If \(D\) is connected and has \(c\) crossings, then \(L(D)\)
has \(4c\) crossings and \(2c+2\) Seifert circles, so
\eqref{eq:morton} reads \(\degrees P_{L(D)}\leq 2c-1\). Our main result
computes the coefficient of \(z^{2c-1}\). To state it, let \(\Gamma\) be
one of the two checkerboard graphs of \(D\), let \(T_\Gamma(X,Y)\) be
its Tutte polynomial, and let \(\beta(\Gamma)\) be the coefficient of
\(X\) in \(T_\Gamma\), which is Crapo's beta invariant
(Section~\ref{sec:tutte}). We write \([z^j]P\) for the coefficient of
\(z^j\) in \(P\).

\begin{theorem}[Top coefficient of the reverse double]\label{thm:beta}
Let \(D\) be a connected alternating link diagram with \(c\geq 2\)
crossings, and let \(\Gamma\) be either of its checkerboard graphs. Then
\[
  [z^{2c-1}]P_{L(D)}(v,z)=(v-v^{-1})\,\beta(\Gamma).
\]
If \(D\) is a reduced alternating diagram of a prime knot, then
\(\beta(\Gamma)>0\), and hence \(\degrees P_{L(D)}=2c-1\).
\end{theorem}

For the standard diagram of the trefoil, \(\Gamma\) is a triangle,
\(T_\Gamma=X^2+X+Y\) and \(\beta(\Gamma)=1\). Among the prime
alternating knots with at most eight crossings, \(\beta(\Gamma)=1\) with
three exceptions: \(\beta(\Gamma)=2\) for \(8_{16}\) and \(8_{17}\), and
\(\beta(\Gamma)=3\) for \(8_{18}\).

The combinatorial core of Theorem~\ref{thm:beta} is a statement about
plane graphs which may be of independent interest. To a connected plane
graph \(\Gamma\) with \(c\geq2\) edges we attach a signed bipartite
graph \(R(\Gamma)\), the vertex--face incidence graph of the medial
graph of \(\Gamma\) with signs given by the two colours of faces, and
show that its signed interior polynomial in the sense of Kato
\cite{Kato} is \(q^c(q-1)\beta(\Gamma)\)
(Proposition~\ref{prop:radial}).

\paragraph{Where primeness enters.}
Suppose that a connected alternating diagram \(D\) is a connected sum
of two diagrams with at least one crossing each. Then each checkerboard
graph \(\Gamma\) of \(D\) is obtained from two graphs
\(\Gamma_1,\Gamma_2\) with at least one edge each by identifying a
vertex of one with a vertex of the other. The Tutte polynomial is
multiplicative for this operation, so
\(T_\Gamma=T_{\Gamma_1}T_{\Gamma_2}\) is a product of two polynomials
without constant term, and \(\beta(\Gamma)=0\). By
Theorem~\ref{thm:beta} the coefficient of \(z^{2c-1}\) vanishes, and
the argument for Theorem~\ref{thm:genus} breaks down exactly where it
must: this is consistent with the composite counterexamples of Jang and
Lee.

\paragraph{Relation to the Kauffman polynomial.}
The integer \(\beta(\Gamma)\) is familiar from Thistlethwaite's work on
the Kauffman polynomial \cite{ThistlethwaiteKauffman}. For a reduced,
prime alternating diagram \(D\) with \(c\) crossings, the Kauffman
polynomial \(\Lambda_D(a,z)\) has \(z\)-degree \(c-1\), and the
coefficient of \(z^{c-1}\) is \(\kappa(a^{-1}+a)\), where \(\kappa\) is
the chromatic invariant of the graph of \(D\); that is,
\(\kappa=\beta(\Gamma)\). Rudolph's congruence \cite{Rudolph} relates
the Kauffman polynomial of a knot to the HOMFLY--PT polynomials of its
reverse parallels modulo \(2\). Gruber \cite{Gruber} combined the two
results and obtained the degree equality of Theorem~\ref{thm:genus},
and with it the conjecture, for every prime alternating knot with
\(\kappa\) odd. These include the algebraic alternating knots, for which
\(\kappa=1\). The first knots with \(\kappa\) even are \(8_{16}\) and
\(8_{17}\). Theorem~\ref{thm:beta} shows that the same integer
\(\beta(\Gamma)\) governs the leading coefficient for the reverse
parallel over the integers, not only modulo \(2\), and this removes
the parity assumption.

In the same circle of ideas, Kidwell and Stoimenow asked whether
\(\degrees P_W=2\degrees F_K+2\) for every Whitehead double \(W\) of a
nontrivial knot \(K\), where \(F_K\) is the Kauffman polynomial of
\(K\) \cite[Problem~1.15]{Ohtsuki}. Since \(\degrees F_K=c(K)-1\) for a
prime alternating knot \cite{ThistlethwaiteKauffman},
Theorem~\ref{thm:genus} answers this question in the affirmative for
all prime alternating knots.

\paragraph{Organization.}
Section~\ref{sec:conventions} fixes conventions.
Section~\ref{sec:seifert} determines the Seifert graph of \(L(D)\).
Section~\ref{sec:interior} recalls Kato's theorem and proves the local
rules for signed interior polynomials that we need.
Section~\ref{sec:delcon} contains the deletion--contraction argument
and the first half of Theorem~\ref{thm:beta}.
Section~\ref{sec:positivity} proves the positivity of
\(\beta(\Gamma)\), and Section~\ref{sec:genus} deduces
Theorem~\ref{thm:genus}.

\section{Conventions}\label{sec:conventions}

\subsection{Diagrams and genera}

All knots and links lie in the oriented three-sphere \(S^3\), and
diagrams are drawn on the oriented two-sphere. For a diagram \(D\) we
write \(c(D)\) for its number of crossings and, if \(D\) is oriented,
\(s(D)\) for its number of Seifert circles and \(w(D)\) for its writhe,
the sum of the signs of its crossings. A Seifert circle is one of the
circles obtained by smoothing every crossing in the
orientation-preserving way. Seifert's algorithm spans these circles by
disks and attaches one band at each crossing. For a diagram \(B\) of a
knot the resulting surface is connected, has one boundary component and
Euler characteristic \(s(B)-c(B)\), so its genus is
\begin{equation}\label{eq:canonical-genus}
  \tfrac12\bigl(c(B)-s(B)+1\bigr).
\end{equation}
The \emph{crossing number} of a knot \(K\) is \(c(K)=\min_Dc(D)\). Its
\emph{Seifert genus} \(g(K)\) is the least genus of a connected
orientable surface with boundary \(K\), and its \emph{canonical genus}
\(g_c(K)\) is the minimum of \eqref{eq:canonical-genus} over all
diagrams \(B\) of \(K\).

The \emph{shadow} of a diagram is its projection with the crossing
information erased, a four-valent graph on the sphere. A diagram is
\emph{connected} if its shadow is connected. The faces of the shadow
are called the faces of the diagram; a connected diagram with \(c\)
crossings has \(c+2\) faces by Euler's formula.

A diagram is \emph{alternating} if overpasses and underpasses alternate
along each component. It is \emph{reduced} if it has no nugatory
crossing, that is, no crossing through which a simple closed curve can
pass without meeting the diagram anywhere else. A knot is alternating
if it has an alternating diagram. A knot is \emph{prime} if it is
nontrivial and every decomposition of it as a connected sum has a
trivial summand.

\subsection{Reverse doubles and Whitehead doubles}\label{sec:doubles}

Let \(K\) be a knot and \(f\in\Z\). Take an embedded annulus with core
\(K\) whose two boundary curves have linking number \(f\) when they are
oriented in parallel; \(f=0\) is the Seifert framing. We write
\(A_f(K)\) for the boundary of this annulus, oriented as the boundary
of the oriented annulus, so that its two components run in opposite
directions along \(K\). The orientation of the annulus plays no role
for us, because reversing all components of a link does not change its
HOMFLY--PT polynomial. In the literature \(A_f(K)\) is the reverse
parallel of \(K\) with framing \(f\) \cite{DiaoMorton}.

Now let \(D\) be a link diagram. Thicken the shadow of \(D\) to a thin
ribbon in the plane, and let the strip that follows an overpass cross
above the strip that follows the corresponding underpass. The ribbon is
the image of a disjoint union of annuli, one for each component of
\(D\), under an immersion into the plane. We orient these annuli by the
orientation of the plane and define the \emph{blackboard reverse
double} \(L(D)\) to be the boundary of the ribbon with the induced
orientation. Thus the two edges of every strip run in opposite
directions, counterclockwise around the strip, and no orientation of
\(D\) is involved. In \(L(D)\) each crossing of \(D\) is replaced by a
\emph{cluster} of four crossings, in which the two edges of the upper
strip pass over the two edges of the lower strip
(Figure~\ref{fig:cluster}).

If \(D\) is a diagram of a knot \(K\), then \(L(D)\) represents
\(A_{w(D)}(K)\). Indeed, the ribbon is an annulus with core \(K\), and
when its two edges are oriented in parallel, each crossing of \(D\)
contributes two crossings of its own sign between them, so that their
linking number is \(w(D)\). Recall that the writhe of a knot diagram
does not depend on its orientation.

\begin{figure}[htbp]
\centering
\begin{tikzpicture}[scale=1.3]
  \draw[directed,rounded corners=6pt]
    (1,1.25) -- (.77,-.31) -- (-.77,-.31) -- (-1,1.25);
  \draw[directed,rounded corners=5pt]
    (-1,-1.25) -- (-.42,-.82) -- (-.42,.41)
      -- (.42,.41) -- (.42,-.82) -- (1,-1.25);
  \draw[crossing] (-.57,-.31) -- (-.27,-.31);
  \draw[crossing] (.42,-.46) -- (.42,-.16);
  \node at (0,-1.68) {\small Clasp};
  \begin{scope}[xshift=4.3cm]
    \draw[strand] (-1,-1.25) .. controls (-.14,-.47) and
      (-.78,-.1) .. (-1,1.25);
    \draw[strand] (1,-1.25) .. controls (.14,-.47) and
      (.78,-.1) .. (1,1.25);
    \draw[strand,rounded corners=6pt] (-.39,-.25) rectangle (.39,.40);
    \node at (0,-1.68) {\small Oriented smoothing};
  \end{scope}
\end{tikzpicture}
\caption{The clasp replaces a pair of oppositely oriented arcs. The
clasp drawn here has two negative crossings, so \(\epsilon=-1\);
exchanging overpasses and underpasses gives \(\epsilon=+1\). Smoothing
both crossings restores the two arcs and adds one small circle.}
\label{fig:clasp}
\end{figure}
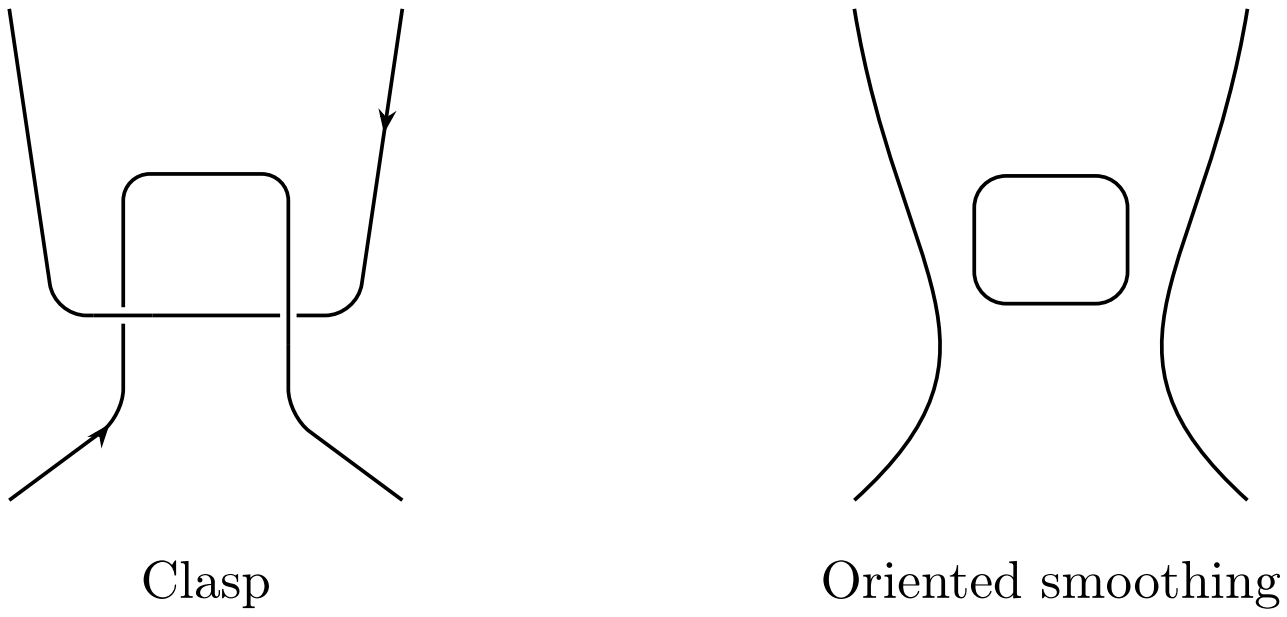

The \(f\)-twisted \emph{Whitehead double} \(W_\epsilon(K,f)\) with clasp
sign \(\epsilon\in\{+1,-1\}\) is the knot obtained from \(A_f(K)\) by
replacing a pair of parallel arcs of its two components with a clasp,
as in Figure~\ref{fig:clasp}. The two crossings of the clasp have the
same sign for either orientation of the knot, and \(\epsilon\) is this
sign. The doubles with \(f=0\) are the untwisted ones. We write
\(W_+\) and \(W_-\) for \(\epsilon=+1\) and \(\epsilon=-1\). With these
conventions \(W_+(\Unknot,-1)\) is the right-handed trefoil and
\(W_+(\Unknot,1)\) is the figure-eight knot. Elsewhere these knots are
often written \(W_\pm(K,m)\), with varying conventions for the signs of
the clasp and of the twists; since Theorem~\ref{thm:genus} covers all
\(f\) and both \(\epsilon\), it does not depend on such choices.

\subsection{The HOMFLY--PT polynomial}

For an oriented link \(L\), the HOMFLY--PT polynomial \(P_L(v,z)\) is
normalized by \(P_{\Unknot}=1\) and the skein relation
\begin{equation}\label{eq:skein}
  v^{-1}P_{L_+}-vP_{L_-}=zP_{L_0}.
\end{equation}
Here \(L_+\) and \(L_-\) have a positive and a negative crossing at a
given site, and \(L_0\) has the oriented smoothing there. We write
\([z^j]P_L\) for the coefficient of \(z^j\), a Laurent polynomial in
\(v\), and \(\degrees P_L\) for the largest \(j\) with
\([z^j]P_L\neq0\). By \eqref{eq:morton} and
\eqref{eq:canonical-genus},
\begin{equation}\label{eq:morton-genus}
  \degrees P_K\leq 2g_c(K)\qquad\text{for every knot }K.
\end{equation}

\subsection{Checkerboard graphs and the beta invariant}\label{sec:tutte}

Colour the faces of a connected diagram \(D\) black and white, so that
faces sharing an edge of the shadow have different colours. The
\emph{checkerboard graph} of a colour has a vertex for each face of
that colour and, for each crossing of \(D\), an edge joining the two
faces of that colour that meet at the crossing; it is a loop if the two
faces coincide. Each checkerboard graph is a connected plane graph with
\(c(D)\) edges, and the two are plane duals of each other.

For a graph \(\Gamma\) with vertex set \(V\) and edge set \(E\), loops
and multiple edges allowed, put \(r(S)=|V|-k(S)\) for
\(S\subseteq E\), where \(k(S)\) is the number of components of the
spanning subgraph with edge set \(S\), isolated vertices included. The
\emph{Tutte polynomial} and the \emph{beta invariant} of \(\Gamma\) are
\[
  T_\Gamma(X,Y)=\sum_{S\subseteq E}
    (X-1)^{r(E)-r(S)}(Y-1)^{|S|-r(S)},\qquad
  \beta(\Gamma)=[X^1Y^0]\,T_\Gamma(X,Y).
\]
We use the following standard facts. If \(e\) is an edge that is
neither a loop nor a bridge, then
\(T_\Gamma=T_{\Gamma-e}+T_{\Gamma/e}\), where \(\Gamma-e\) is \(\Gamma\)
with \(e\) deleted and \(\Gamma/e\) is \(\Gamma\) with \(e\) contracted.
If \(\Gamma\) has \(b\) bridges, \(\ell\) loops and no other edges, then
\(T_\Gamma=X^bY^\ell\). If \(\Gamma\) is a connected plane graph with
dual \(\Gamma^*\), then \(T_{\Gamma^*}(X,Y)=T_\Gamma(Y,X)\).

\begin{lemma}\label{lem:beta}
Let \(\Gamma\) be a graph with at least two edges.
\begin{enumerate}
\item[\textup{(a)}] \([X^1Y^0]T_\Gamma=[X^0Y^1]T_\Gamma\).
\item[\textup{(b)}] If \(\Gamma\) is a connected plane graph, then
  \(\beta(\Gamma^*)=\beta(\Gamma)\).
\item[\textup{(c)}] \textup{(Crapo)} \(\beta(\Gamma)>0\) if and only
  if the cycle matroid of \(\Gamma\) is connected, that is, any two
  edges of \(\Gamma\) lie on a common cycle.
\end{enumerate}
\end{lemma}

\begin{proof}
(a) Put \(r=r(E)\). A subset \(S\) contributes \(a(-1)^{a-1}(-1)^b\) to
\([X^1Y^0]T_\Gamma\) and \((-1)^ab(-1)^{b-1}\) to \([X^0Y^1]T_\Gamma\),
where \(a=r-r(S)\) and \(b=|S|-r(S)\). Since \(a-b=r-|S|\) and
\(a+b\equiv r+|S|\) modulo \(2\), the difference of the two
coefficients is
\[
  -\sum_{S\subseteq E}(r-|S|)(-1)^{r+|S|}.
\]
This vanishes when \(|E|\geq2\), because the polynomial
\(\sum_S(-t)^{|S|}=(1-t)^{|E|}\) and its derivative both vanish at
\(t=1\). Part (b) follows from (a) and the duality formula for
\(T_\Gamma\). Part (c) is due to Crapo \cite{Crapo}; see
\cite[Theorem~8.1]{OxleyWelsh}.
\end{proof}

\section{The Seifert graph of a reverse double}\label{sec:seifert}

The \emph{signed Seifert graph} of an oriented diagram has a vertex for
each Seifert circle and, for each crossing, an edge joining the two
Seifert circles that meet at the crossing, with the sign of the
crossing. It is a bipartite graph, possibly with multiple edges. In
this section we determine the signed Seifert graph of \(L(D)\).

\subsection{Corner signs}

Let \(x\) be a crossing of a link diagram \(D\). Four rays of the
shadow start at \(x\): two overpass rays, which are opposite to each
other, and two underpass rays. They cut a neighbourhood of \(x\) into
four \emph{corners}. A corner is an \emph{\(A\)-corner} if, seen from
\(x\), it lies counterclockwise from an overpass ray, and a
\emph{\(B\)-corner} if it lies counterclockwise from an underpass ray.
Opposite corners have the same type and adjacent corners have different
types. These are the usual labels of the Kauffman bracket, and they do
not depend on any orientation of \(D\).

\begin{figure}[htbp]
\centering
\begin{tikzpicture}[scale=1.3]
  \begin{scope}
    \fill[black!14] (-1.14,.56) rectangle (-.56,1.14);
    \fill[black!14] (.56,-1.14) rectangle (1.14,-.56);
    \draw[directed] (-.42,1.14) -- (-.42,-1.14);
    \draw[directed] (.42,-1.14) -- (.42,1.14);
    \draw[crossing] (-1.14,.42) -- (1.14,.42);
    \draw[crossing] (-1.14,-.42) -- (1.14,-.42);
    \draw[directed] (1.14,.42) -- (-1.14,.42);
    \draw[directed] (-1.14,-.42) -- (1.14,-.42);
    \node at (-.85,.85) {\small\(+\)};
    \node at (.85,.85) {\small\(-\)};
    \node at (-.85,-.85) {\small\(-\)};
    \node at (.85,-.85) {\small\(+\)};
    \node at (0,-1.6) {\small Cluster};
  \end{scope}
  \begin{scope}[xshift=4.3cm]
    \draw[strand,rounded corners=6pt]
      (-.42,-.42) rectangle (.42,.42);
    \foreach \i/\j in {-1/-1,-1/1,1/-1,1/1}{
      \draw[strand,rounded corners=5pt]
        ({1.14*\i},{.42*\j}) -- ({.42*\i},{.42*\j})
        -- ({.42*\i},{1.14*\j});
    }
    \node at (0,-1.6) {\small Oriented smoothing};
  \end{scope}
  \begin{scope}[xshift=8.6cm]
    \node[nd] (x) at (0,0) {};
    \node[wv] (nw) at (-.95,.95) {};
    \node[wv] (ne) at (.95,.95) {};
    \node[wv] (sw) at (-.95,-.95) {};
    \node[wv] (se) at (.95,-.95) {};
    \draw[posedge] (x) -- (nw);
    \draw[negedge] (x) -- (ne);
    \draw[negedge] (x) -- (sw);
    \draw[posedge] (x) -- (se);
    \node at (-.72,.33) {\small\(+\)};
    \node at (.72,.33) {\small\(-\)};
    \node at (-.72,-.33) {\small\(-\)};
    \node at (.72,-.33) {\small\(+\)};
    \node at (0,-1.6) {\small Seifert graph};
  \end{scope}
\end{tikzpicture}
\caption{Left: the cluster of \(L(D)\) at a crossing of \(D\) whose
overpass is horizontal, with the signs of its four crossings; the
\(B\)-corners are shaded. Middle: its oriented smoothing, a central
circle and four corner arcs. Right: the corresponding part of the
signed Seifert graph. The square vertex is the central circle, and the
round vertices are the circles of the faces at the four corners.}
\label{fig:cluster}
\end{figure}
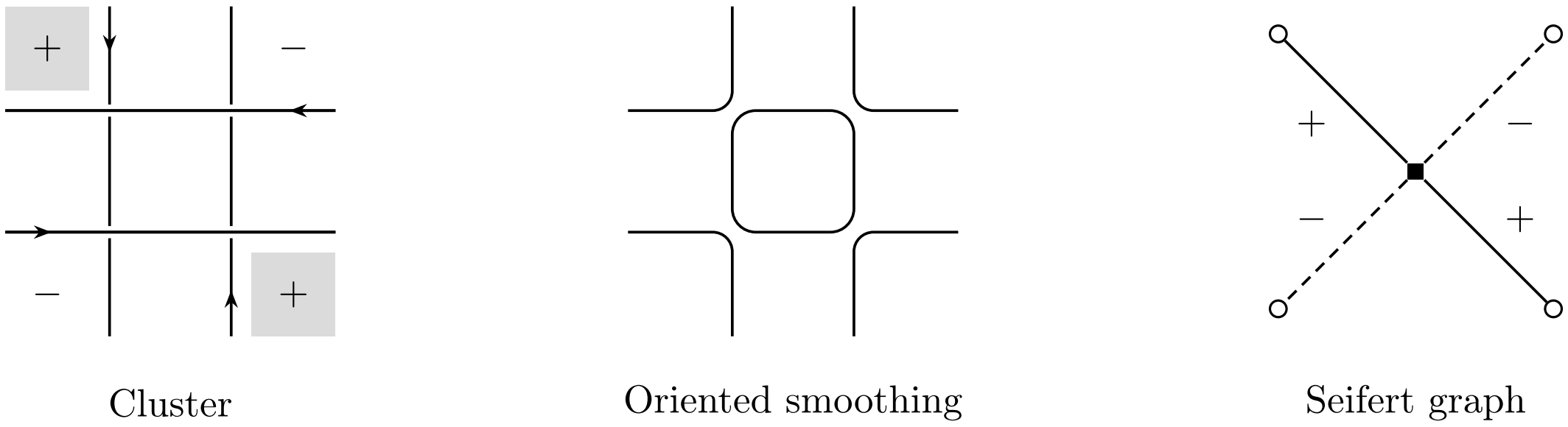

\begin{lemma}[Corner signs]\label{lem:corner}
In the cluster of \(L(D)\) at a crossing \(x\) of \(D\), the four
segments between the crossings of the cluster run counterclockwise
around the centre. The crossing of the cluster at an \(A\)-corner of
\(x\) is negative, and the crossing at a \(B\)-corner is positive.
\end{lemma}

\begin{proof}
Rotate the picture so that the overpass of \(D\) at \(x\) is horizontal,
as in Figure~\ref{fig:cluster}. Each strip of the ribbon is oriented by
the plane, so its boundary runs counterclockwise around it. Hence the
lower edge of the horizontal strip runs east and its upper edge west,
while the right edge of the vertical strip runs north and its left edge
south. In particular the four inner segments run counterclockwise
around the centre. A crossing whose overpass has direction \(o\) and
whose underpass has direction \(u\) has the sign of \(\det(o,u)\). At
the north-east crossing \(o\) points west and \(u\) north, so the sign
is \(-1\). In the same way the signs at the north-west, south-west and
south-east crossings are \(+1\), \(-1\) and \(+1\). Finally, the
north-east and south-west corners lie counterclockwise from the two
overpass rays, so they are the \(A\)-corners.
\end{proof}

\begin{lemma}[Seifert circles]\label{lem:circles}
Let \(D\) be a connected link diagram with \(c\) crossings. Then
\(L(D)\) has \(4c\) crossings and writhe \(0\), and its Seifert circles
are one \emph{central circle} for each crossing of \(D\) and one
\emph{face circle} for each face of \(D\), so that
\(s(L(D))=2c+2\). Each crossing in the cluster of a crossing \(x\) of
\(D\) joins the central circle of \(x\) to the face circle of the face
at the corresponding corner of \(x\).
\end{lemma}

\begin{proof}
By Lemma~\ref{lem:corner} the four inner segments of a cluster run
coherently around its centre. Smoothing the four crossings therefore
splits off a central circle, made of the four inner segments, and
leaves four corner arcs, each of which joins the two edges of the
ribbon that bound one corner of \(x\) (Figure~\ref{fig:cluster}).
Between two clusters, an edge of the ribbon that borders a face \(F\)
of \(D\) runs along the boundary of \(F\) from one corner of \(F\) to
the next. So the ribbon edges and corner arcs adjacent to \(F\) close
up to a single circle, the boundary of the disk \(F\) pushed slightly
into \(F\). This gives \(c\) central circles and \(c+2\) face circles.
The crossing at a corner of \(x\) is where the central circle of \(x\)
and the corner arc touched before smoothing, so it joins these two
circles in the Seifert graph. The writhe vanishes because every cluster
has two crossings of each sign.
\end{proof}

\subsection{Alternating diagrams}

\begin{lemma}\label{lem:alternating}
Let \(D\) be a connected alternating link diagram with at least one
crossing. Then all corners of any given face of \(D\) have the same
type. Colouring the faces with \(B\)-corners black and the faces with
\(A\)-corners white gives a checkerboard colouring of \(D\).
\end{lemma}

\begin{proof}
Let \(\rho\) be a ray of the shadow at a crossing. Seen from the
crossing, the corner counterclockwise from \(\rho\) is an \(A\)-corner
if \(\rho\) is an overpass ray and a \(B\)-corner if \(\rho\) is an
underpass ray; for the corner clockwise from \(\rho\) it is the other
way round. Now walk along an edge of the shadow from a crossing \(x\)
to the next crossing \(y\), and look at the corners to the left of the
edge at its two ends. At \(x\) this corner lies counterclockwise from
the ray along which we leave, and at \(y\) it lies clockwise from the
ray along which we arrive. Since \(D\) is alternating, one of these two
rays is an overpass ray and the other an underpass ray, so the two
corners have the same type. The same holds on the right. The corners of
a face are joined cyclically by the edges on its boundary, and
consecutive corners lie on the same side of the edge between them, so
they all have the same type. Two faces that share an edge have adjacent
corners at an end of that edge, hence different types.
\end{proof}

From now on the faces of a connected alternating diagram are coloured
as in Lemma~\ref{lem:alternating}. By Lemma~\ref{lem:corner}, black is
the positive colour: the cluster crossings at black corners are
positive and those at white corners are negative.

\begin{definition}\label{def:radial}
Let \(\Gamma\) be a connected plane graph with at least one edge. The
signed bipartite graph \(R(\Gamma)\) has an \emph{edge-node} \(x_e\) for
each edge \(e\) of \(\Gamma\), a \emph{black vertex} for each vertex of
\(\Gamma\), and a \emph{white vertex} for each face of \(\Gamma\). For
each edge \(e\), the node \(x_e\) is joined by a positive edge to each
endpoint of \(e\), and by a negative edge to each face incident with
\(e\). Both are counted with multiplicity: if \(e\) is a loop, its two
positive edges are parallel, and if \(e\) is a bridge, the same face
lies on both sides of \(e\) and its two negative edges are parallel.
\end{definition}

If \(\Gamma\) has \(c\) edges, then \(R(\Gamma)\) has \(4c\) edges and,
by Euler's formula, \(c+(c+2)\) vertices. Up to the signs, \(R(\Gamma)\)
is the vertex--face incidence graph of the medial graph of \(\Gamma\).

\begin{proposition}\label{prop:seifert-graph}
Let \(D\) be a connected alternating link diagram with at least one
crossing, and let \(\Gamma\) be its black checkerboard graph. Then the
signed Seifert graph of \(L(D)\) is \(R(\Gamma)\).
\end{proposition}

\begin{proof}
The edges of \(\Gamma\) are the crossings of \(D\), its vertices are the
black faces of \(D\), and its faces correspond to the white faces of
\(D\). By Lemma~\ref{lem:circles} the Seifert graph of \(L(D)\) has a
vertex for each crossing and for each face of \(D\), and the four edges
at the vertex of a crossing \(x\) lead to the faces at the four corners
of \(x\). By Lemmas~\ref{lem:corner} and~\ref{lem:alternating} these
edges are positive at the two black corners, which are the endpoints of
the edge \(x\) of \(\Gamma\), and negative at the two white corners,
which are the faces of \(\Gamma\) on the two sides of that edge.
\end{proof}

\section{Signed interior polynomials}\label{sec:interior}

\subsection{Definition and Kato's theorem}

Let \(H\) be a bipartite graph with at least one vertex; multiple edges
are allowed. Write \(V(H)\) and \(E(H)\) for its vertex and edge sets.
A \emph{weighting} of \(H\) is a function
\(\omega\colon E(H)\to\R_{\geq0}\). Its \emph{weight} is the sum of its
values, and its \emph{load vector} is the vector in \(\R^{V(H)}\) whose
coordinate at a vertex is the sum of the values of \(\omega\) on the
edges at that vertex. Let \(\Lambda_n(H)\) be the set of vectors in
\(\Z^{V(H)}\) that are load vectors of weightings of weight \(n\), and
put
\[
  F_H(q)=\sum_{n\geq0}|\Lambda_n(H)|\,q^n,
  \qquad
  \poly^0_H(q)=(1-q)^{|V(H)|-1}F_H(q).
\]
Thus \(\Lambda_0(H)\) consists of the zero vector, and \(F_H=1\) if
\(H\) has no edges. Clearly \(\Lambda_n(H)\), and hence \(\poly^0_H\),
depends only on \(V(H)\) and on which pairs of vertices are joined by an
edge.

A \emph{signed} bipartite graph \(G\) is a bipartite graph each of whose
edges carries a sign. Let \(E_+(G)\) and \(E_-(G)\) be its sets of
positive and negative edges, and define
\begin{equation}\label{eq:signed}
  \poly_G(q)=\sum_{S\subseteq E_-(G)}(-1)^{|S|}\,
                    \poly^0_{G\setminus S}(q).
\end{equation}
Here \(G\setminus S\) has the same vertices as \(G\), and its signs are
ignored by \(\poly^0\).

Equivalently, \(\Lambda_n(H)\) is the set of lattice points in the
\(n\)-th dilate of the root polytope of \(H\), the convex hull of the
vectors \(\mathbf e_u+\mathbf e_w\) for the edges \(uw\) of \(H\), where
\(\mathbf e_u\) is the coordinate vector at \(u\). So \(F_H\) is the
Ehrhart series of this polytope, and \(\poly^0_H\) and \(\poly_G\) are
the interior polynomial and the signed interior polynomial of Kato
\cite[Definition~2.9 and Theorem~4.10]{Kato}, including his convention
for disconnected graphs. Both are polynomials in \(q\). Kato's main
theorem identifies the top of the HOMFLY--PT polynomial of any diagram.

\begin{citedtheorem}[Kato {\cite[Theorem~1.1]{Kato}}]
Let \(B\) be an oriented link diagram with signed Seifert graph \(G\).
Then
\[
  [z^{c(B)-s(B)+1}]P_B(v,z)
     = v^{\,w(B)-s(B)+1}\,\poly_G(v^2).
\]
\end{citedtheorem}

\begin{corollary}\label{cor:kato-double}
Let \(D\) be a connected alternating link diagram with \(c\geq1\)
crossings and black checkerboard graph \(\Gamma\). Then
\[
  [z^{2c-1}]P_{L(D)}(v,z)= v^{-2c-1}\,\poly_{R(\Gamma)}(v^2).
\]
\end{corollary}

\begin{proof}
By Lemma~\ref{lem:circles}, \(c(L(D))-s(L(D))+1=2c-1\) and
\(w(L(D))-s(L(D))+1=-2c-1\). By
Proposition~\ref{prop:seifert-graph} the signed Seifert graph of
\(L(D)\) is \(R(\Gamma)\).
\end{proof}

\subsection{Local rules}

The rest of this section collects the rules by which we compute
\(\poly_{R(\Gamma)}\). Throughout, \(G\) is a signed bipartite graph.
For a set \(F\) of edges of \(G\), let \(G^F\) be \(G\) with the signs
of the edges in \(F\) reversed.

\begin{lemma}[Sign changes]\label{lem:sign}
For every set \(F\) of edges of \(G\),
\[
  \poly_{G^F}=\sum_{T\subseteq F}(-1)^{|T\cap E_+(G)|}\,
     \poly_{G\setminus T}.
\]
In particular, for a single edge \(e\) we have
\(\poly_{G^{\{e\}}}=\poly_G-\poly_{G\setminus e}\) if \(e\) is positive
in \(G\), and \(\poly_{G^{\{e\}}}=\poly_G+\poly_{G\setminus e}\) if
\(e\) is negative in \(G\).
\end{lemma}

\begin{proof}
Let \(e\) be positive in \(G\). The negative edges of \(G^{\{e\}}\) are
those of \(G\) together with \(e\), and splitting the sum
\eqref{eq:signed} for \(G^{\{e\}}\) according to whether \(S\) contains
\(e\) gives \(\poly_G-\poly_{G\setminus e}\). If \(e\) is negative in
\(G\), apply this to \(G^{\{e\}}\), in which \(e\) is positive, and
note that \(G^{\{e\}}\setminus e=G\setminus e\). The general formula
follows by induction on \(|F|\), reversing one sign at a time.
\end{proof}

\begin{lemma}[Parallel edges]\label{lem:parallel}
Let \(e_1\) and \(e_2\) be two edges of \(G\) with the same endpoints.
\begin{enumerate}
\item[\textup{(a)}] If one of them is positive and the other negative,
  then \(\poly_G=0\).
\item[\textup{(b)}] If both are positive, then
  \(\poly_G=\poly_{G\setminus e_1}\).
\item[\textup{(c)}] If both are negative, then
  \(\poly_G=-\poly_{G\setminus e_1}\).
\end{enumerate}
\end{lemma}

\begin{proof}
Recall that \(\poly^0_H\) only depends on which pairs of vertices of
\(H\) are joined. (a) Let \(e_2\) be the negative edge. For
\(S\subseteq E_-(G)\setminus\{e_2\}\), the terms of \(S\) and
\(S\cup\{e_2\}\) in \eqref{eq:signed} cancel, because \(e_1\) keeps
the endpoints joined. (b) is clear, since \(S\) only ranges over
negative edges. (c) For
\(S'\subseteq E_-(G)\setminus\{e_1,e_2\}\) put \(H=G\setminus S'\). The
four sets \(S'\cup U\) with \(U\subseteq\{e_1,e_2\}\) contribute
\((-1)^{|S'|}\) times
\[
  \poly^0_H-2\,\poly^0_H+\poly^0_{H\setminus\{e_1,e_2\}}
  =-\bigl(\poly^0_{H\setminus e_1}
          -\poly^0_{H\setminus\{e_1,e_2\}}\bigr),
\]
because deleting only one of \(e_1,e_2\) leaves their endpoints
joined. Summing the right-hand side over \(S'\) with the signs
\((-1)^{|S'|}\) gives \(-\poly_{G\setminus e_1}\).
\end{proof}

\begin{lemma}[Alternating four-cycles]\label{lem:four-cycle}
If \(G\) contains a cycle of length four whose edges alternate in sign,
then \(\poly_G=0\).
\end{lemma}

This is the case of four-cycles in Kato's vanishing theorem for
alternating cycles \cite[Theorem~1.2]{Kato}. We include the short
proof.

\begin{proof}
Let \(p_1,p_2\) be the positive and \(n_1,n_2\) the negative edges of
the cycle. Fix \(S'\subseteq E_-(G)\setminus\{n_1,n_2\}\) and
\(n\geq0\), and put \(H=G\setminus S'\). The graphs \(H\),
\(H\setminus n_1\), \(H\setminus n_2\) and
\(H\setminus\{n_1,n_2\}\) have the same vertices, so it suffices to
prove that
\begin{equation}\label{eq:incl-excl}
  |\Lambda_n(H)|-|\Lambda_n(H\setminus n_1)|
  -|\Lambda_n(H\setminus n_2)|
  +|\Lambda_n(H\setminus\{n_1,n_2\})|=0 .
\end{equation}
Every vertex of the cycle lies on one positive and one negative edge of
the cycle. So if \(\omega\) is a weighting of \(H\) and
\(0\leq t\leq\min(\omega(n_1),\omega(n_2))\), then lowering the values
on \(n_1,n_2\) by \(t\) and raising the values on \(p_1,p_2\) by \(t\)
changes neither the weight nor the load vector. With
\(t=\min(\omega(n_1),\omega(n_2))\) this shows that
\(\Lambda_n(H)=\Lambda_n(H\setminus n_1)\cup
\Lambda_n(H\setminus n_2)\). Next let \(\lambda\) lie in both sets on
the right, say \(\lambda\) is the load vector of \(\omega_1\) and of
\(\omega_2\), where \(\omega_1(n_1)=0\) and \(\omega_2(n_2)=0\). Some
convex combination \(\omega\) of \(\omega_1\) and \(\omega_2\) satisfies
\(\omega(n_1)=\omega(n_2)\), and it has the same weight and load
vector. Moving this common value to \(p_1,p_2\) as before gives a
weighting that vanishes on \(n_1\) and \(n_2\). Hence
\(\Lambda_n(H\setminus n_1)\cap\Lambda_n(H\setminus n_2)
=\Lambda_n(H\setminus\{n_1,n_2\})\), and \eqref{eq:incl-excl} is the
inclusion--exclusion formula.
\end{proof}

\begin{lemma}[Vertices with one edge]\label{lem:leaf}
Let \(t\) be a vertex of \(G\) with exactly one incident edge, and let
\(A=G-t\) be \(G\) with \(t\) and this edge removed. Then
\(\poly_G=\poly_A\) if the edge is positive, and \(\poly_G=q\,\poly_A\)
if it is negative.
\end{lemma}

\begin{lemma}[Vertices with two edges]\label{lem:two-edges}
Let \(t\) be a vertex of \(G\) with exactly two incident edges, leading
to distinct vertices \(s_1\neq s_2\). Let \(A=G-t\), and let \(M\) be
obtained from \(A\) by identifying \(s_1\) with \(s_2\), keeping all
edges and their signs. Then
\[
  \poly_G=
  \begin{cases}
    \poly_A+q\,\poly_M & \text{if both edges at \(t\) are positive,}\\
    -q\,\poly_A+q\,\poly_M & \text{if both are negative,}\\
    q\,\poly_M & \text{if they have opposite signs.}
  \end{cases}
\]
\end{lemma}

\begin{proof}[Proof of Lemmas~\ref{lem:leaf} and~\ref{lem:two-edges}]
We first forget the signs and prove three identities for a bipartite
graph \(H\) and a vertex \(t\) of \(H\):
\begin{align}
  \poly^0_H&=(1-q)\,\poly^0_{H-t}
     &&\text{if \(t\) is isolated,}\label{eq:isolated}\\
  \poly^0_H&=\poly^0_{H-t}
     &&\text{if \(t\) has exactly one neighbour,}\label{eq:one}\\
  \poly^0_H&=\poly^0_{H-t}+q\,\poly^0_{M}
     &&\text{if \(t\) has exactly two neighbours \(s_1,s_2\),}
     \label{eq:two}
\end{align}
where in \eqref{eq:two} the graph \(M\) is \(H-t\) with \(s_1\) and
\(s_2\) identified. Note that \(|V(H-t)|=|V(H)|-1\) and
\(|V(M)|=|V(H)|-2\).

If \(t\) is isolated, its load is always zero, so \(F_H=F_{H-t}\),
which is \eqref{eq:isolated}. If \(t\) has a single neighbour \(s\),
let \(\lambda\in\Lambda_n(H)\) have coordinate \(j\) at \(t\). The
edges at \(t\) carry total weight \(j\), and removing them leaves a
weighting of \(H-t\) whose load vector is \(\lambda\) with the
coordinate at \(t\) dropped and the coordinate at \(s\) lowered by
\(j\). This is a bijection between the vectors in \(\Lambda_n(H)\) with
coordinate \(j\) at \(t\) and \(\Lambda_{n-j}(H-t)\). Hence
\(F_H=F_{H-t}/(1-q)\), which is \eqref{eq:one}.

Now let \(t\) have two neighbours \(s_1,s_2\). A weighting of
\(H-t\) is also a weighting of \(M\), with the same weight, and its
load vector for \(M\) is obtained by adding the coordinates at \(s_1\)
and \(s_2\). A weighting of \(H\) of weight \(n\) with load \(j\) at
\(t\) consists of a weighting of \(H-t\) of weight \(n-j\) and of
weights on the edges at \(t\), of total \(a\) on those to \(s_1\) and
\(j-a\) on those to \(s_2\), for some \(0\leq a\leq j\).

Fix \(j\geq0\) and \(\mu\in\Lambda_{n-j}(M)\). The weightings of
\(H-t\) whose load vector for \(M\) is \(\mu\) form a nonempty compact
convex set, so their loads at \(s_1\) fill a closed interval
\([\alpha,\beta]\). The vectors in \(\Lambda_{n-j}(H-t)\) that merge to
\(\mu\) are determined by their coordinate at \(s_1\), and these
coordinates are exactly the integers in \([\alpha,\beta]\). By the
preceding paragraph, the load vectors of \(H\) that have coordinate
\(j\) at \(t\) and come from weightings of \(H-t\) merging to \(\mu\)
are likewise determined by their coordinate at \(s_1\), which ranges
over \([\alpha,\beta+j]\), and such a vector is integral if and only if
this coordinate is an integer. The interval \([\alpha,\beta+j]\)
contains exactly \(j\) more integers than \([\alpha,\beta]\). Every
vector in \(\Lambda_n(H)\) arises in this way for exactly one pair
\((j,\mu)\), so summing over \(\mu\) and \(j\) gives
\[
  |\Lambda_n(H)|=\sum_{j\geq0}\Bigl(|\Lambda_{n-j}(H-t)|
     +j\,|\Lambda_{n-j}(M)|\Bigr),
  \qquad\text{that is,}\qquad
  F_H=\frac{F_{H-t}}{1-q}+\frac{q\,F_M}{(1-q)^2},
\]
and multiplying by \((1-q)^{|V(H)|-1}\) gives \eqref{eq:two}.

Now we put the signs back. Let \(t\) have exactly one edge \(e\) in
\(G\). In \eqref{eq:signed}, a set \(S\) either avoids \(e\), and then
\(\poly^0_{G\setminus S}=\poly^0_{A\setminus S}\) by \eqref{eq:one}, or
contains \(e\), which is possible only if \(e\) is negative, and then
\(\poly^0_{G\setminus S}=(1-q)\poly^0_{A\setminus(S\setminus e)}\) by
\eqref{eq:isolated}. So \(\poly_G=\poly_A\) if \(e\) is positive and
\(\poly_G=\poly_A-(1-q)\poly_A=q\,\poly_A\) if \(e\) is negative.

Let \(t\) have exactly two edges in \(G\), and let
\(S'\subseteq E_-(A)\). By \eqref{eq:isolated}--\eqref{eq:two}, the
unsigned polynomial of \(G\setminus S'\) with none, one, or both of the
edges at \(t\) removed is, respectively,
\[
  \poly^0_{A\setminus S'}+q\,\poly^0_{M\setminus S'},\qquad
  \poly^0_{A\setminus S'},\qquad
  (1-q)\,\poly^0_{A\setminus S'} .
\]
If both edges at \(t\) are positive, only the first occurs. If exactly
one is negative, the first occurs with sign \(+\) and the second with
sign \(-\), leaving \(q\,\poly^0_{M\setminus S'}\). If both are
negative, we get the first, minus twice the second, plus the third,
which is \(-q\,\poly^0_{A\setminus S'}+q\,\poly^0_{M\setminus S'}\).
Since \(E_-(M)=E_-(A)\), summing over \(S'\) with the signs
\((-1)^{|S'|}\) gives the three cases of Lemma~\ref{lem:two-edges}.
\end{proof}

\section{Deletion and contraction}\label{sec:delcon}

Throughout this section \(\Gamma\) is a connected plane graph with
\(c\geq1\) edges. The edge-ends at a vertex of \(\Gamma\) are cyclically
ordered by the embedding, and consecutive edge-ends at a vertex bound a
corner of a face.

\subsection{The recursion}

Let \(e\) be an edge of \(\Gamma\) that is neither a loop nor a bridge.
Then \(e\) has two distinct endpoints, there are two distinct faces on
its two sides, and \(\Gamma-e\) and \(\Gamma/e\) are again connected
plane graphs.

\begin{figure}[htbp]
\centering
\begin{tikzpicture}[scale=1.3]
  \begin{scope}
    \fill[black!14] (0,0) rectangle (1.7,1.05);
    \fill[black!14] (-1.05,-1.05) rectangle (0,0);
    \fill[black!14] (1.7,-1.05) rectangle (2.75,0);
    \draw[strand] (-1.05,0) -- (2.75,0);
    \draw[strand] (0,-1.05) -- (0,1.05);
    \draw[strand] (1.7,-1.05) -- (1.7,1.05);
    \node at (.85,.55) {\(u\)};
    \node at (.85,-.58) {\(\varphi\)};
    \fill (0,0) circle (1.3pt);
    \fill (1.7,0) circle (1.3pt);
    \node at (.2,-.2) {\small\(e\)};
    \node at (1.47,-.2) {\small\(e'\)};
    \node at (.85,-1.6) {\small Medial graph near \(e\)};
  \end{scope}
  \begin{scope}[xshift=6.3cm]
    \node[nd] (x) at (0,0) {};
    \node[nd] (y) at (1.7,0) {};
    \node[bv] (u1) at (.85,.85) {};
    \node[wv] (f2) at (.85,-.85) {};
    \node[wv] (f1) at (-.85,.85) {};
    \node[bv] (u2) at (-.85,-.85) {};
    \draw[posedge] (x) -- (u1);
    \draw[negedge] (x) -- (f2);
    \draw[posedge] (x) -- (u2);
    \draw[negedge] (x) -- (f1);
    \draw[posedge] (y) -- (u1);
    \draw[negedge] (y) -- (f2);
    \node at (-.38,0) {\small\(x_e\)};
    \node at (2.13,0) {\small\(x_{e'}\)};
    \node at (.85,1.15) {\small\(u\)};
    \node at (.85,-1.17) {\small\(\varphi\)};
    \node at (.85,-1.6) {\small Part of \(R(\Gamma)\)};
  \end{scope}
\end{tikzpicture}
\caption{Left: the medial graph of \(\Gamma\) near an edge \(e\); the
shaded faces are vertices of \(\Gamma\) and the white faces are faces
of \(\Gamma\). The edge \(e'\) follows \(e\) around the vertex \(u\)
through the face \(\varphi\). Right: the corresponding part of
\(R(\Gamma)\), with positive edges solid and negative edges dashed. The
four-cycle \(C(u,\varphi)\) through \(x_e\), \(u\), \(x_{e'}\) and
\(\varphi\) has signs \(+,+,-,-\).}
\label{fig:four-cycle}
\end{figure}
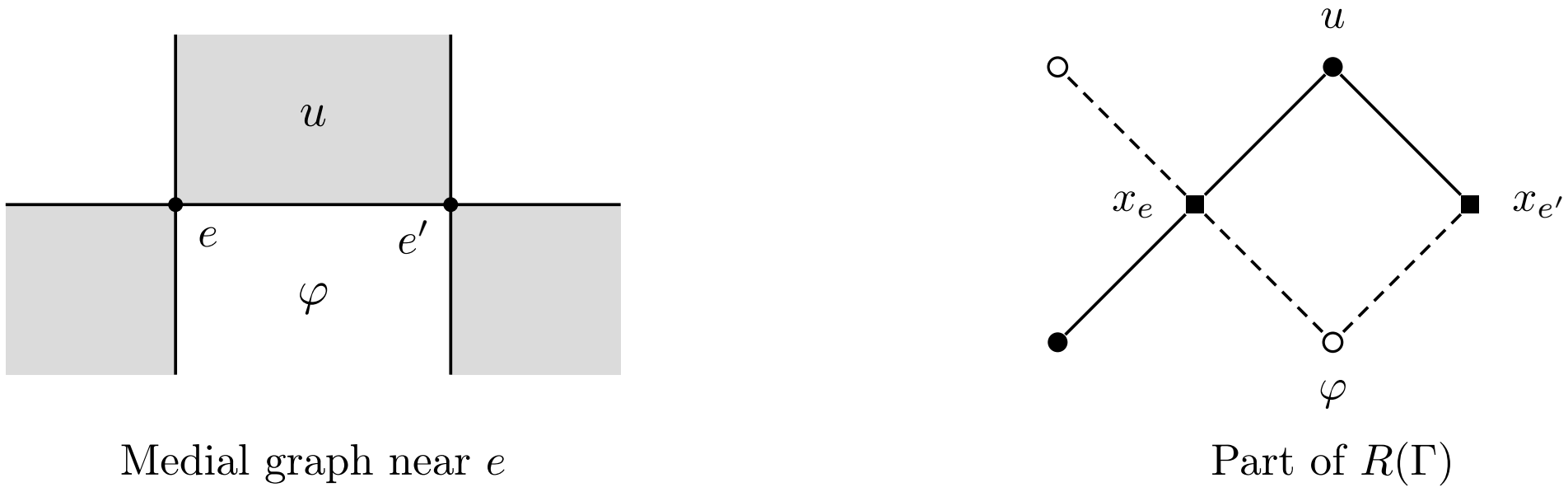

Let \(u\) be an endpoint of \(e\) and \(\varphi\) a face incident with
\(e\). One of the two corners at \(u\) next to \(e\) belongs to
\(\varphi\). Let \(e'\) be the edge whose end bounds this corner
together with the end of \(e\); in other words, \(e'\) follows \(e\)
around \(u\) through \(\varphi\). Then
\begin{equation}\label{eq:neighbour}
  e'\neq e,\qquad\text{and \(e'\) is incident with both \(u\) and
  \(\varphi\).}
\end{equation}
Indeed, if \(e'=e\), then either both ends of \(e\) are at \(u\) and
\(e\) is a loop, or the end of \(e\) is the only edge-end at \(u\), so
that \(u\) has degree one and \(e\) is a bridge. Consequently, in
\(R(\Gamma)\) the vertices \(x_e,u,x_{e'},\varphi\) span a four-cycle
\(C(u,\varphi)\), whose edges have the signs \(+,+,-,-\) in this cyclic
order (Figure~\ref{fig:four-cycle}).

\begin{proposition}[Deletion--contraction]\label{prop:rec}
Let \(e\) be an edge of \(\Gamma\) that is neither a loop nor a bridge.
Then
\[
  \poly_{R(\Gamma)}
   =q\bigl(\poly_{R(\Gamma-e)}+\poly_{R(\Gamma/e)}\bigr).
\]
\end{proposition}

\begin{proof}
Let \(u_1\neq u_2\) be the endpoints of \(e\) and
\(\varphi_1\neq\varphi_2\) the faces on its two sides. In
\(G=R(\Gamma)\) the node \(x=x_e\) has four edges: positive edges
\(b_1,b_2\) to \(u_1,u_2\), and negative edges \(a_1,a_2\) to
\(\varphi_1,\varphi_2\). For a set \(T\) of these four edges put
\(J_T=\poly_{G\setminus T}\), and write \(I=J_\emptyset\). Let \(A=G-x\)
be \(G\) with the node \(x\) and its four edges removed, and let \(A_B\)
and \(A_W\) be obtained from \(A\) by identifying \(u_1\) with \(u_2\),
respectively \(\varphi_1\) with \(\varphi_2\). Deleting \(e\) from
\(\Gamma\) merges the two faces at \(e\), and contracting \(e\) merges
its two endpoints; all other incidences between edges, vertices and
faces are unchanged. Hence
\begin{equation}\label{eq:AW-AB}
  A_W=R(\Gamma-e)\qquad\text{and}\qquad A_B=R(\Gamma/e).
\end{equation}

\emph{Step 1: \(J_{\{b_i,a_j\}}=0\) for all \(i,j\in\{1,2\}\).} Let
\(\{i,i'\}=\{j,j'\}=\{1,2\}\). In \(G\setminus\{b_i,a_j\}\) the node
\(x\) has two edges left, the positive edge \(b_{i'}\) to \(u_{i'}\) and
the negative edge \(a_{j'}\) to \(\varphi_{j'}\). By
Lemma~\ref{lem:two-edges}, \(J_{\{b_i,a_j\}}=q\,\poly_M\), where \(M\)
is obtained from \(A\) by identifying \(u_{i'}\) with \(\varphi_{j'}\).
By \eqref{eq:neighbour} there is an edge \(e'\neq e\) of \(\Gamma\)
incident with both \(u_{i'}\) and \(\varphi_{j'}\). Its node is still
present in \(M\), where it has a positive and a negative edge to the
identified vertex. So \(\poly_M=0\) by Lemma~\ref{lem:parallel}(a).

\emph{Step 2: if a set \(F\) of edges at \(x\) contains \(b_i\) and
\(a_j\) for some \(i,j\), then \(\poly_{G^F}=0\).} The four-cycle
\(C(u_i,\varphi_j)\) contains \(b_i\) and \(a_j\) and no other edge at
\(x\). In \(G^F\) its signs are \(-,+,-,+\), and
Lemma~\ref{lem:four-cycle} applies.

\emph{Step 3.} Apply Lemma~\ref{lem:sign} to \(F=\{b_i,a_j\}\). By
Steps 1 and 2,
\[
   0=I-J_{\{b_i\}}+J_{\{a_j\}}-J_{\{b_i,a_j\}}
     =I-J_{\{b_i\}}+J_{\{a_j\}}
\]
for all \(i,j\). Thus the two polynomials \(J_{\{b_i\}}\) have a common
value \(J_b\), the two polynomials \(J_{\{a_j\}}\) have a common value
\(J_a\), and
\begin{equation}\label{eq:I}
  I=J_b-J_a .
\end{equation}

\emph{Step 4.} Apply Lemma~\ref{lem:sign} to \(F=\{b_1,b_2,a_1\}\) and
to \(F=\{b_1,a_1,a_2\}\). The left-hand sides vanish by Step 2, and the
terms \(J_{\{b_i,a_j\}}\) vanish by Step 1. When three of the four
edges are deleted, \(x\) is left with one edge, and
Lemma~\ref{lem:leaf} gives
\(J_{\{b_1,b_2,a_1\}}=q\,\poly_A\) and
\(J_{\{b_1,a_1,a_2\}}=\poly_A\). Therefore
\[
\begin{aligned}
 0&=I-2J_b+J_a+J_{\{b_1,b_2\}}+q\,\poly_A,\\
 0&=I-J_b+2J_a+J_{\{a_1,a_2\}}-\poly_A .
\end{aligned}
\]
By Lemma~\ref{lem:two-edges},
\[
 J_{\{b_1,b_2\}}=-q\,\poly_A+q\,\poly_{A_W},\qquad
 J_{\{a_1,a_2\}}=\poly_A+q\,\poly_{A_B}.
\]
Substituting these and \eqref{eq:I} into the two equations gives
\(J_b=q\,\poly_{A_W}\) and \(J_a=-q\,\poly_{A_B}\). So
\(I=q(\poly_{A_W}+\poly_{A_B})\) by \eqref{eq:I}, and the proposition
follows from \eqref{eq:AW-AB}.
\end{proof}

\subsection{Graphs of bridges and loops}

\begin{lemma}\label{lem:terminal}
Suppose that every edge of \(\Gamma\) is a bridge or a loop.
\begin{enumerate}
\item[\textup{(a)}] If \(c=1\), then \(\poly_{R(\Gamma)}=-q\) if the
  edge is a bridge, and \(\poly_{R(\Gamma)}=q^2\) if it is a loop.
\item[\textup{(b)}] If \(c\geq2\), then \(\poly_{R(\Gamma)}=0\).
\end{enumerate}
\end{lemma}

\begin{proof}
(a) Let the edge \(e\) be a bridge. Then \(\Gamma\) has two vertices
and one face. In \(R(\Gamma)\) each black vertex is joined to \(x_e\) by
one positive edge and to nothing else, and \(x_e\) is joined to the
white vertex by two parallel negative edges. Lemma~\ref{lem:leaf}
removes the two black vertices, Lemma~\ref{lem:parallel}(c) replaces
the parallel pair by a single negative edge at the cost of a sign, and
Lemma~\ref{lem:leaf} then gives \(\poly_{R(\Gamma)}=-q\), since the
polynomial of a single vertex is \(1\). If \(e\) is a loop, each of the
two white vertices is joined to \(x_e\) by one negative edge and to
nothing else, and \(x_e\) is joined to the black vertex by two parallel
positive edges. Lemmas~\ref{lem:leaf} and~\ref{lem:parallel}(b) give
\(\poly_{R(\Gamma)}=q^2\).

(b) We claim that \(\Gamma\) has a bridge with an endpoint of degree
one, or a loop that is the whole boundary of a face. Deleting the loops
of \(\Gamma\) leaves a tree. Suppose first that this tree has an edge,
and let \(u\) be one of its leaves. If there is no loop at \(u\), the
tree edge at \(u\) is a bridge and \(u\) has degree one. Otherwise each
loop at \(u\) bounds two disks in the sphere. Take, for each loop, the
disk that does not contain the tree edge at \(u\), and choose a loop
for which this disk \(\Delta\) is minimal. No vertex other than \(u\)
lies in \(\Delta\), since it would be joined to \(u\) by a path in the
tree that starts along the tree edge, outside \(\Delta\), and cannot
cross the loop. No further loop at \(u\) lies in \(\Delta\), by
minimality. So the interior of \(\Delta\) is a face bounded by the loop
alone. If the tree is a single vertex, the same argument works with a
point in some face in place of the tree edge.

\emph{A bridge \(e\) with an endpoint \(u\) of degree one.} Let \(u'\)
be the other endpoint of \(e\), and \(\varphi\) the face on both sides
of \(e\). In \(G=R(\Gamma)\) the black vertex \(u\) is joined only to
\(x_e\), by a positive edge, and \(x_e\) is joined to \(\varphi\) by two
parallel negative edges and to \(u'\) by a positive edge. By
Lemmas~\ref{lem:leaf} and~\ref{lem:parallel}(c),
\(\poly_G=-\poly_{G'}\), where in \(G'\) the node \(x_e\) has exactly
two edges, a positive one to \(u'\) and a negative one to \(\varphi\).
By Lemma~\ref{lem:two-edges}, \(\poly_{G'}=q\,\poly_M\), where \(M\) is
obtained from \(G'-x_e\) by identifying \(u'\) with \(\varphi\). Since
\(c\geq2\) and \(\Gamma\) is connected, there are further edge-ends at
\(u'\). Let \(e'\) be the edge whose end follows that of \(e\) around
\(u'\). The corner between them belongs to \(\varphi\), so \(e'\neq e\)
is incident with \(u'\) and with \(\varphi\), and its node has a
positive and a negative edge to the identified vertex of \(M\). Hence
\(\poly_M=0\) by Lemma~\ref{lem:parallel}(a).

\emph{A loop \(\ell\) bounding a face \(\varphi_0\).} Let \(u\) be the
vertex of \(\ell\) and \(\varphi\) the face on the other side of
\(\ell\). In \(G\) the white vertex \(\varphi_0\) is joined only to
\(x_\ell\), by a negative edge, and \(x_\ell\) is joined to \(u\) by two
parallel positive edges and to \(\varphi\) by a negative edge. By
Lemmas~\ref{lem:leaf} and~\ref{lem:parallel}(b),
\(\poly_G=q\,\poly_{G'}\), where in \(G'\) the node \(x_\ell\) has a
positive edge to \(u\) and a negative edge to \(\varphi\), and again
\(\poly_{G'}=q\,\poly_M\) with \(u\) and \(\varphi\) identified in
\(M\). The two ends of \(\ell\) are consecutive at \(u\), with the
corner of \(\varphi_0\) between them. As \(c\geq2\) and \(\Gamma\) is
connected, there are further edge-ends at \(u\), and the one next to
\(\ell\) on the other side belongs to an edge \(e'\neq\ell\) incident
with \(u\) and \(\varphi\). As before, \(\poly_M=0\).
\end{proof}

\subsection{The interior polynomial of \texorpdfstring{\(R(\Gamma)\)}{R(Gamma)}}

\begin{proposition}\label{prop:radial}
Let \(\Gamma\) be a connected plane graph with \(c\geq1\) edges. Then
\[
 \poly_{R(\Gamma)}(q)
   = q^{c}\Bigl(q\,[X^0Y^1]T_\Gamma-[X^1Y^0]T_\Gamma\Bigr).
\]
If \(c\geq2\), then
\(\poly_{R(\Gamma)}(q)=q^{c}(q-1)\,\beta(\Gamma)\).
\end{proposition}

\begin{proof}
We use induction on \(c\). Suppose first that every edge of \(\Gamma\)
is a bridge or a loop, say \(b\) bridges and \(\ell\) loops, so that
\(T_\Gamma=X^bY^\ell\). If \(c=1\), the right-hand side is \(-q\) for a
bridge and \(q^2\) for a loop, in agreement with
Lemma~\ref{lem:terminal}(a). If \(c\geq2\), both sides vanish by
Lemma~\ref{lem:terminal}(b). Otherwise \(\Gamma\) has an edge \(e\) that
is neither a loop nor a bridge. Then \(c\geq2\), the graphs
\(\Gamma-e\) and \(\Gamma/e\) are connected plane graphs with
\(c-1\geq1\) edges, and the formula for \(\Gamma\) follows from the
formulas for \(\Gamma-e\) and \(\Gamma/e\) by
Proposition~\ref{prop:rec} and the relation
\(T_\Gamma=T_{\Gamma-e}+T_{\Gamma/e}\). The last assertion follows from
Lemma~\ref{lem:beta}(a).
\end{proof}

\begin{proof}[Proof of Theorem~\ref{thm:beta}, first assertion]
Let \(\Gamma\) be the black checkerboard graph of \(D\). The white one
is its plane dual and has the same beta invariant by
Lemma~\ref{lem:beta}(b), so it suffices to treat \(\Gamma\). By
Corollary~\ref{cor:kato-double} and Proposition~\ref{prop:radial}, with
\(q=v^2\),
\[
  [z^{2c-1}]P_{L(D)}(v,z)=v^{-2c-1}\cdot v^{2c}(v^2-1)\,\beta(\Gamma)
  =(v-v^{-1})\,\beta(\Gamma). \qedhere
\]
\end{proof}

\section{Positivity for prime alternating knots}\label{sec:positivity}

\begin{lemma}\label{lem:positive}
Let \(D\) be a reduced alternating diagram of a prime knot \(K\), and
let \(\Gamma\) be a checkerboard graph of \(D\). Then \(c(D)=c(K)\),
the graph \(\Gamma\) has neither a loop nor a cut vertex, and
\(\beta(\Gamma)>0\).
\end{lemma}

\begin{proof}
A reduced alternating diagram has the least number of crossings among
all diagrams of its knot \cite[Corollary~1]{Thistlethwaite}, so
\(c(D)=c(K)\). Since \(K\) is nontrivial, \(c(D)\geq3\).

A loop of \(\Gamma\) at a face \(v\) of \(D\) is a crossing \(x\) at
which \(v\) has two corners. Joining these corners inside \(v\) gives a
simple closed curve that meets \(D\) only at \(x\), so \(x\) would be
nugatory.

Suppose that \(v\) is a cut vertex of \(\Gamma\). A \emph{branch} at
\(v\) consists of a component of \(\Gamma-v\), the vertex \(v\), and
the edges between them. By planarity, the edge-ends at \(v\) of two
different branches do not interlace in the cyclic order around \(v\).
Hence there is a branch \(\Gamma_1\) whose edge-ends at \(v\) are
consecutive. Let \(\Gamma_2\) be the union of the other branches. Then
\(\Gamma_1\) and \(\Gamma_2\) meet only in \(v\), and there is a simple
closed curve \(\gamma\) on the sphere that passes through \(v\), meets
\(\Gamma\) only in \(v\), and separates \(\Gamma_1-v\) from
\(\Gamma_2-v\). Outside \(v\) the curve runs inside a single face of
\(\Gamma\). In terms of the diagram, \(\gamma\) runs through one face
of each colour, crosses \(D\) transversally in exactly two points, and
has crossings of \(D\) on both sides. So \(D\) is a connected sum of
two diagrams \(D_1\) and \(D_2\), each with at least one and fewer than
\(c(D)\) crossings, and \(K\) is the connected sum of the knots that
they represent. Since \(K\) is prime, one of these knots is trivial,
say the one represented by \(D_2\). Then \(D_1\) is a diagram of \(K\)
with fewer than \(c(D)=c(K)\) crossings, which is absurd.

So \(\Gamma\) is a connected graph with at least three edges, without
loops and without cut vertices. If \(\Gamma\) has two vertices, all its
edges are parallel, and any two of them form a cycle. Otherwise
\(\Gamma\) is \(2\)-connected, and by a theorem of Whitney any two
edges of a \(2\)-connected graph lie on a common cycle. In both cases
\(\beta(\Gamma)>0\) by Lemma~\ref{lem:beta}(c).
\end{proof}

\begin{proof}[Proof of Theorem~\ref{thm:beta}, second assertion]
By Lemma~\ref{lem:positive}, \(\beta(\Gamma)>0\), so the coefficient of
\(z^{2c-1}\) in \(P_{L(D)}\) is not zero. By Lemma~\ref{lem:circles}
and Morton's inequality \eqref{eq:morton},
\(\degrees P_{L(D)}\leq 2c-1\). Hence \(\degrees P_{L(D)}=2c-1\).
\end{proof}

\section{Whitehead doubles}\label{sec:genus}

\subsection{Skein relations for twists and clasps}

\begin{lemma}[Change of framing]\label{lem:framing}
For every knot \(K\) and every \(f\in\Z\),
\[
   P_{A_{f+1}(K)}=v^{-2}P_{A_f(K)}-v^{-1}z .
\]
\end{lemma}

\begin{proof}
Adding a full twist to the annulus adds two crossings between its
boundary curves. With parallel orientations these crossings have the
sign of the change of \(f\), so with the opposite orientations of
\(A_f(K)\) the twist that raises \(f\) by one consists of two negative
crossings. Apply \eqref{eq:skein} at one of them, with
\(L_-=A_{f+1}(K)\). Switching the crossing lets the two crossings
cancel by a Reidemeister~II move, so \(L_+=A_f(K)\). Smoothing it joins
the two boundary curves into one curve, which, after the remaining
crossing is removed by a Reidemeister~I move, is the boundary of the
annulus cut along an arc from one boundary curve to the other. A
cut-open annulus is a disk, so \(L_0\) is an unknot, and
\eqref{eq:skein} reads \(v^{-1}P_{A_f(K)}-vP_{A_{f+1}(K)}=z\).
\end{proof}

This is the framing change formula of
\cite[Theorem~2.5]{DiaoMorton}, written for the normalization
\(P_{\Unknot}=1\).

\begin{lemma}[Clasp]\label{lem:clasp}
For every knot \(K\) and every \(f\in\Z\),
\[
 P_{W_+(K,f)}=v^2+vz\,P_{A_f(K)},\qquad
 P_{W_-(K,f)}=v^{-2}-v^{-1}z\,P_{A_f(K)}.
\]
\end{lemma}

\begin{proof}
Apply \eqref{eq:skein} at one of the two crossings of the clasp.
Switching this crossing lets the clasp come apart by a
Reidemeister~II move. The two hooks then retract, and what remains is
the boundary of the annulus cut along an arc from one boundary curve to
the other, which is an unknot. Smoothing the crossing turns the other
crossing of the clasp into a kink, and after the kink is removed by a
Reidemeister~I move we are left with \(A_f(K)\). For \(\epsilon=+1\)
this gives \(v^{-1}P_{W_+(K,f)}-v=zP_{A_f(K)}\), and for
\(\epsilon=-1\) it gives \(v^{-1}-vP_{W_-(K,f)}=zP_{A_f(K)}\).
\end{proof}

\subsection{A diagram of genus \texorpdfstring{\(c(D)\)}{c(D)}}

The next lemma holds for all knots and is known. For the blackboard
framing it goes back to \cite{Tripp,Nakamura}, and the device of hiding
the twists inside a cluster appears in
\cite[Figure~4(a)]{BrittenhamJensen}; see also
\cite[Proposition~2.1]{JangLee12}.

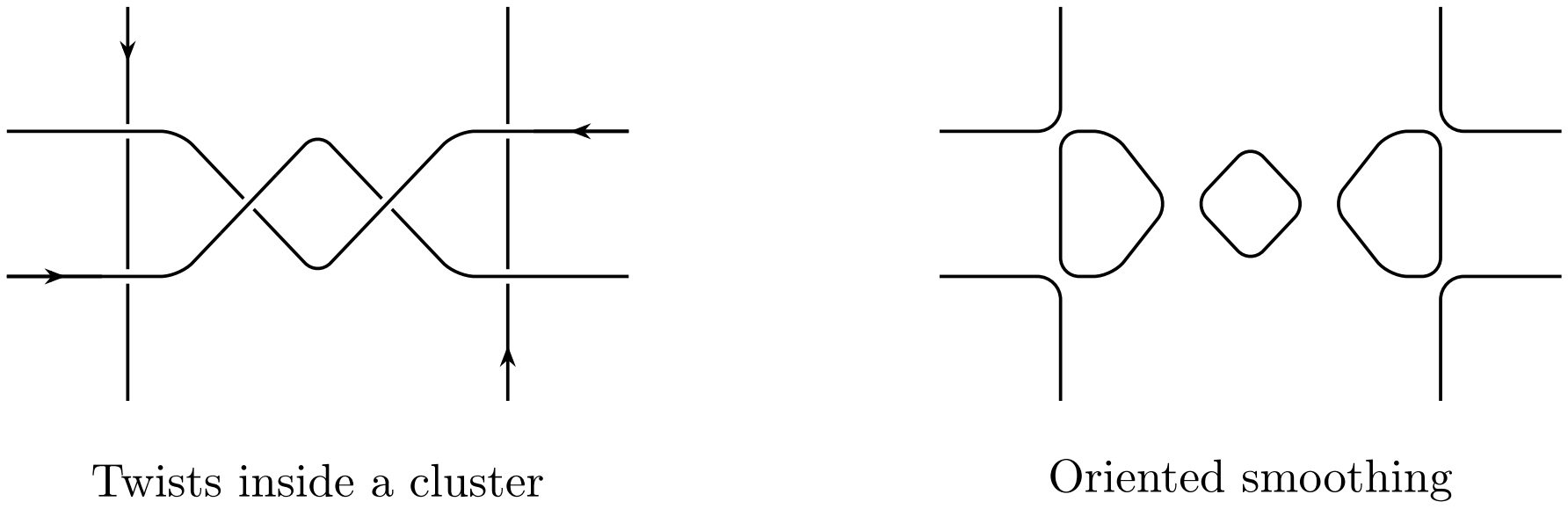
\begin{figure}[htbp]
\centering
\begin{tikzpicture}[scale=1.3]
  \begin{scope}
    \draw[directed] (-1.1,1.14) -- (-1.1,-1.14);
    \draw[directed] (1.1,-1.14) -- (1.1,1.14);
    \draw[crossing,rounded corners=4pt]
      (-1.8,-.42) -- (-.8,-.42) -- (0,.42) -- (.8,-.42) -- (1.8,-.42);
    \draw[crossing,rounded corners=4pt]
      (1.8,.42) -- (.8,.42) -- (0,-.42) -- (-.8,.42) -- (-1.8,.42);
    \draw[crossing] (-.56,-.168) -- (-.24,.168);
    \draw[directedmid] (1.8,.42) -- (1.25,.42);
    \draw[directedmid] (-1.8,-.42) -- (-1.25,-.42);
    \node at (0,-1.6) {\small Twists inside a cluster};
  \end{scope}
  \begin{scope}[xshift=5.4cm]
    \foreach \i/\j in {-1/-1,-1/1,1/-1,1/1}{
      \draw[strand,rounded corners=5pt]
        ({1.8*\i},{.42*\j}) -- ({1.1*\i},{.42*\j})
        -- ({1.1*\i},{1.14*\j});
    }
    \draw[strand,rounded corners=4pt]
      (-1.1,.42) -- (-1.1,-.42) -- (-.8,-.42) -- (-.47,0)
      -- (-.8,.42) -- cycle;
    \draw[strand,rounded corners=4pt]
      (1.1,.42) -- (1.1,-.42) -- (.8,-.42) -- (.47,0)
      -- (.8,.42) -- cycle;
    \draw[strand,rounded corners=4pt]
      (-.33,0) -- (0,.35) -- (.33,0) -- (0,-.35) -- cycle;
    \node at (0,-1.6) {\small Oriented smoothing};
  \end{scope}
\end{tikzpicture}
\caption{A cluster with \(h=2\) half-twists inserted between the two
edges of the upper strip, and its oriented smoothing. The central
circle of Figure~\ref{fig:cluster} is replaced by two circles and
\(h-1\) small ones.}
\label{fig:twists}
\end{figure}

\begin{lemma}\label{lem:upper}
Let \(D\) be a diagram of a knot \(K\) with \(c\geq1\) crossings. For
every \(f\in\Z\) and either clasp sign \(\epsilon\), the knot
\(W_\epsilon(K,f)\) has a diagram with \(4c+2+h\) crossings and
\(2c+3+h\) Seifert circles, where \(h=2|f-w(D)|\). Consequently
\[
  g_c\bigl(W_\epsilon(K,f)\bigr)\leq c(D).
\]
\end{lemma}

\begin{proof}
Start with \(L(D)\), which has \(4c\) crossings and \(2c+2\) Seifert
circles by Lemma~\ref{lem:circles} and represents \(A_{w(D)}(K)\).
Insert the clasp on a stretch of the ribbon between two clusters. This
adds two crossings and, as Figure~\ref{fig:clasp} shows, one Seifert
circle, without changing the other Seifert circles. The result is a
diagram of \(W_\epsilon(K,w(D))\) with \(4c+2\) crossings and \(2c+3\)
Seifert circles.

To reach the framing \(f\), the ribbon needs \(|f-w(D)|\) further full
twists, that is, \(h\) half-twists of the appropriate handedness. A
twisted portion of the ribbon can be slid along the ribbon, and we
slide it into a cluster, to the place between the two crossings that
the upper strip makes with one edge of the lower strip and the two
crossings that it makes with the other edge
(Figure~\ref{fig:twists}). There the two edges of the upper strip run
in opposite directions and, before the twists are inserted, both
belong to the central circle of the cluster. If \(h>0\), the oriented
smoothing of the \(h\) new crossings produces \(h-1\) small circles
between consecutive crossings and a turnback at each end of the twisted
portion, and each turnback closes off one half of the former central
circle. So the central circle is replaced by two circles and \(h-1\)
small ones: the number of Seifert circles grows by \(h\), and so does
the number of crossings. By \eqref{eq:canonical-genus} the Seifert
surface of the resulting diagram has genus
\[
 \tfrac12\bigl((4c+2+h)-(2c+3+h)+1\bigr)=c .\qedhere
\]
\end{proof}

\subsection{Proof of Theorem~\ref{thm:genus}}

Let \(D\) be a reduced alternating diagram of \(K\) and put \(c=c(D)\).
By Lemma~\ref{lem:positive}, \(c=c(K)\geq3\). By
Theorem~\ref{thm:beta}, \(\degrees P_{L(D)}=2c-1\), and \(L(D)\)
represents \(A_{w(D)}(K)\). Since \(2c-1>1\), iterating
Lemma~\ref{lem:framing} in either direction shows that
\(\degrees P_{A_f(K)}=2c-1\) for every \(f\); the coefficient of
\(z^{2c-1}\) is multiplied by \(v^{-2}\) each time \(f\) is raised by
one. By Lemma~\ref{lem:clasp},
\[
  \degrees P_{W_\epsilon(K,f)}=2c
\]
for both clasp signs. Morton's inequality in the form
\eqref{eq:morton-genus} gives \(c\leq g_c(W_\epsilon(K,f))\), and
Lemma~\ref{lem:upper} gives \(g_c(W_\epsilon(K,f))\leq c\). This proves
Theorem~\ref{thm:genus}. \qed

\begin{remark}[Seifert genus]\label{rem:genus-one}
Every Whitehead double \(W_\epsilon(K,f)\) bounds a surface of genus
one, obtained by plumbing an unknotted annulus with one full twist,
which carries the clasp, onto the annulus with core \(K\) and framing
\(f\). This surface is orientable and connected, has one boundary
component and Euler characteristic \(-1\). In the situation of
Theorem~\ref{thm:genus} the polynomial \(P_{W_\epsilon(K,f)}\) has
positive \(z\)-degree, so the double is knotted and its Seifert genus
is exactly one. Thus the Whitehead doubles of a prime alternating knot
\(K\) have Seifert genus \(1\) and canonical genus \(c(K)\).
\end{remark}

\subsubsection*{Declaration of generative AI use}

This paper grew out of a broader research project at the intersection of modular forms and Hecke algebras. The author developed the initial satellite construction and carried out the initial derivations. During work on one of the project’s subproblems, GPT-6.2 Sol generated the proof that led to this paper. The author audited the proofs in the manuscript and takes full responsibility for its contents.


\begin{thebibliography}{99}

\bibitem{BrittenhamJensen}
M.~Brittenham and J.~Jensen,
\emph{Canonical genus and the Whitehead doubles of pretzel knots}.
Preprint, 2006.
\href{https://arxiv.org/abs/math/0608765}{arXiv:math/0608765}.
A later version, \emph{Canonical genus and the Whitehead doubles of
certain alternating knots}, is on the first author's
\href{https://www.math.unl.edu/~mbrittenham2/papers/pdf/pretzel2k.pdf}{web page}.

\bibitem{Crapo}
H.~H.~Crapo,
\emph{A higher invariant for matroids}.
J. Combin. Theory \textbf{2} (1967), 406--417.

\bibitem{DiaoMorton}
Y.~Diao and H.~R.~Morton,
\emph{The braid indices of the reverse parallel links of alternating knots}.
Algebr. Geom. Topol. \textbf{24} (2024), 2957--2970.
\href{https://arxiv.org/abs/2302.05579}{arXiv:2302.05579}.

\bibitem{Gruber}
H.~Gruber,
\emph{On knot polynomials of annular surfaces and their boundary links}.
Math. Proc. Cambridge Philos. Soc. \textbf{147} (2009), 173--183.
\href{https://arxiv.org/abs/math/0406106}{arXiv:math/0406106}.

\bibitem{JangLee12}
H.~J.~Jang and S.~Y.~Lee,
\emph{The canonical genus for Whitehead doubles of a family of alternating knots}.
Topology Appl. \textbf{159} (2012), 3563--3582.
\href{https://arxiv.org/abs/1106.1259}{arXiv:1106.1259}.

\bibitem{JangLee}
H.~J.~Jang and S.~Y.~Lee,
\emph{Crossing number of an alternating knot and canonical genus of its Whitehead double}.
Topology Appl. \textbf{301} (2021), 107516.
\href{https://doi.org/10.1016/j.topol.2020.107516}{Journal article};
\href{https://arxiv.org/abs/1409.0594}{arXiv:1409.0594}.

\bibitem{Kato}
K.~Kato,
\emph{Interior polynomial for signed bipartite graphs and the HOMFLY polynomial}.
J. Knot Theory Ramifications \textbf{29} (2020), 2050077.
\href{https://kkkato.upper.jp/paper/JKTR2020.pdf}{Author's copy};
\href{https://arxiv.org/abs/1705.05063}{arXiv:1705.05063}.
We cite the numbering of the published version.

\bibitem{Miura}
T.~Miura,
\emph{Local move of alternating knot preserving canonical genus of its Whitehead double}.
J. Knot Theory Ramifications \textbf{29} (2020), 2050052.
\href{https://doi.org/10.1142/S0218216520500522}{Journal article}.

\bibitem{Morton}
H.~R.~Morton,
\emph{Seifert circles and knot polynomials}.
Math. Proc. Cambridge Philos. Soc. \textbf{99} (1986), 107--109.
\href{https://www.liverpool.ac.uk/~su14/papers/seifertcircles.pdf}{Author's copy}.

\bibitem{Nakamura}
T.~Nakamura,
\emph{On the crossing number of 2-bridge knot and the canonical genus of its Whitehead double}.
Osaka J. Math. \textbf{43} (2006), 609--623.
\href{https://doi.org/10.18910/9238}{Journal article}.

\bibitem{Ohtsuki}
T.~Ohtsuki (editor),
\emph{Problems on invariants of knots and 3-manifolds}.
Geom. Topol. Monogr. \textbf{4} (2002), 377--572.
\href{https://arxiv.org/abs/math/0406190}{arXiv:math/0406190}.

\bibitem{OxleyWelsh}
J.~Oxley and D.~Welsh,
\emph{Chromatic, flow and reliability polynomials: the complexity of their coefficients}.
Combin. Probab. Comput. \textbf{11} (2002), 403--426.
\href{https://www.math.lsu.edu/~oxley/jodw.pdf}{Author's copy}.

\bibitem{Rudolph}
L.~Rudolph,
\emph{A congruence between link polynomials}.
Math. Proc. Cambridge Philos. Soc. \textbf{107} (1990), 319--327.

\bibitem{Thistlethwaite}
M.~B.~Thistlethwaite,
\emph{A spanning tree expansion of the Jones polynomial}.
Topology \textbf{26} (1987), 297--309.
\href{https://webhomes.maths.ed.ac.uk/~v1ranick/papers/thistlewaitejones.pdf}{Article}.

\bibitem{ThistlethwaiteKauffman}
M.~B.~Thistlethwaite,
\emph{Kauffman's polynomial and alternating links}.
Topology \textbf{27} (1988), 311--318.

\bibitem{Tripp}
J.~J.~Tripp,
\emph{The canonical genus of Whitehead doubles of a family torus knots}.
J. Knot Theory Ramifications \textbf{11} (2002), 1233--1242.
\href{https://doi.org/10.1142/S0218216502002219}{Journal article}.

\end{thebibliography}
\end{document}